\documentclass[12pt]{amsart}
\usepackage[bib,julia]{ulthiel}
\usepackage{booktabs}
\usepackage{placeins}
\usepackage[margin=3cm]{geometry}
\hypersetup{hidelinks,pdftitle={Braiding universality in the Haagerup center},
  pdfauthor={Ulrich Thiel}}
\lstdefinestyle{paper}{style=juliapromptstyle,aboveskip=6pt plus 2pt,belowskip=6pt plus 2pt}
\DeclareMathOperator{\U}{U}
\DeclareMathOperator{\SU}{SU}
\DeclareMathOperator{\PU}{PU}
\DeclareMathOperator{\PGL}{PGL}

\newcommand{\cC}{\mathcal C}
\newcommand{\cA}{\mathcal A}
\newcommand{\cD}{\mathcal D}
\newcommand{\cH}{\mathcal H}
\newcommand{\cZ}{\mathcal Z}
\newcommand{\mus}{\mathcal M}
\newcommand{\IrrC}{\Irr(\cC)}
\title[Braiding universality in the Haagerup center]{Braiding universality in the Haagerup center}
\author[U. Thiel]{Ulrich Thiel}
\address{Department of Mathematics, University of Kaiserslautern--Landau (RPTU), Postfach 3049, 67663 Kaiserslautern, Germany}
\email{ulrich.thiel@rptu.de}
\date{22 December 2026}

\begin{document}
\begin{abstract}
Let $X$ be one of the six simple objects of smallest nontrivial dimension in the
center of the Haagerup fusion category. We show that, for every $n\ge4$, the closure of the image of the braid group $B_n$
in the product of the unitary groups of all multiplicity spaces of $X^{\otimes n}$ contains the product of their
special unitary groups. In particular, the image of $B_n$ in the projective unitary group of each multiplicity space is
dense, so $X$ is braiding universal in the sense of Rowell and Wang: every projective unitary operator on such a space
can be approximated by braids. This confirms an expectation of Hong, Rowell, and Wang from 2008. To prove it, we establish a
general criterion for density that reduces the claim to finitely many conditions on three and four strands.
M\"aurer, Vercleyen, and I recently determined the complete $F$-symbols and $R$-symbols of the center with the
algorithm of M\"aurer and me, implemented in our software package TensorCategories.jl, which is based on the open
source computer algebra system OSCAR. This makes it possible to verify these conditions by explicit computations.
\end{abstract}
\maketitle

\section{Introduction}

Let $\cC$ be a unitary modular category and let $X$ be a simple object
of $\cC$. The braiding of $X$ with itself defines an action of the braid group
$B_n$ by composition on $\End_{\cC}(X^{\otimes n})$ and on the multiplicity spaces
\[
 V_X(T,n)=\Hom_{\cC}(T,X^{\otimes n})
\]
for all simple objects $T$. Both actions are unitary, for the Hermitian forms coming from the unitary structure of $\cC$. Since $\cC$ is semisimple, we have
\[
 \End_{\cC}(X^{\otimes n})\simeq
 \bigoplus_T\End_{\CC}(V_X(T,n))\simeq
 \bigoplus_T V_X(T,n)^{\oplus\dim V_X(T,n)}
\]
as representations of $B_n$. So, the irreducible constituents of $\End_{\cC}(X^{\otimes n})$ are those of the spaces
$V_X(T,n)$. Following \textcite[Definition~5.3]{RW2018}, $X$ is called \emph{braiding universal}
if, for all sufficiently large $n$, the image of $B_n$ on every irreducible
constituent $W$ of $\End_{\cC}(X^{\otimes n})$, thus of the $V_X(T,n)$, is dense in the projective unitary group
$\PU(W)$, see also \Autoref{rem:universality}. This holds in particular if, for every $T$, the image of $B_n$ is dense
in $\PU(V_X(T,n))$.
In topological quantum computation, the category $\cC$ models a system of
anyons and $V_X(T,n)$ is the state space of $n$ anyons of type $X$ with
total charge $T$. Universality then means that arbitrary quantum gates can
be approximated, up to a phase, by moving anyons around each other.

Which objects are braiding universal? The property F conjecture by
\textcite[Conjecture~2.3]{NaiduRowell2011}, in the form for objects stated by
\textcite[Conjecture~6.2]{RW2018}, predicts that the images of the braid groups $B_n$ are
finite for all $n$ if and only if $\dim(X)^2\in\ZZ$, where $\dim(X)$ denotes the
Frobenius--Perron dimension of $X$. One direction, that finite images imply $\dim(X)^2\in\ZZ$, was proved recently and independently by
\textcite[Corollary~1.2]{LiRuan2026} and \textcite[Corollary~5.6]{Asher2026}, under assumptions that hold for unitary categories. So, if $\dim(X)^2\notin\ZZ$, the image of $B_n$ is infinite for some $n$,
and then for all larger $n$, since tensoring with identity strands is faithful. A finite image is not dense in $\PU(W)$ if $\dim W>1$, and \textcite[Section~5.3]{RW2018} read the conjecture as saying that $X$ is braiding universal if and
only if $\dim(X)^2\notin\ZZ$. This is stronger than the conjecture, since infinite images need not be dense.

\subsection*{The Haagerup center}
The Haagerup fusion category $\cH_3$ is unitary, since it is an even part of a subfactor of finite depth \parencite[Theorem~1.4 and Section~2.17]{GS2012}. Let $\cC$ be its unitary center, which is a unitary modular category, braided equivalent to the Drinfeld center \parencite[Theorem~6.4]{Muger2003}. It was
studied by \textcite{HRW2008} as a candidate for an exotic modular category,
i.e., one not coming from the standard constructions. They show that a related
category, the center of the even part of the $E_6$ subfactor, yields universal
quantum computation and write in the abstract that ``the same is expected for
the Haagerup case''. But they also explain in Section~6 that they cannot even
conclude that a braid image is infinite ``without considerably more work''. Infinitude now follows for every simple object $X$ of $\cC$ with $\dim(X)^2\notin\ZZ$ \parencite{LiRuan2026,Asher2026}. Density does not, and to my knowledge it was open.

The modular data of $\cC$ has long been known
\parencite{Izumi2001,EvansGannon2011}, and it determines the eigenvalues of the generators of $B_n$ on the spaces $V_X(T,n)$
\parencite{BarterJonesTucker2018,NgRowellWen2024}. If the generators have only two or three distinct eigenvalues, and these satisfy a no-cycle condition, there are strong restrictions on the closure of the image \parencite[Theorem~1.1]{FLW2002}, \parencite[Theorem~3.3]{LRW2005}. In many examples this gives density, see \textcite[Section~5.3.1]{RW2018}. On the representations of $B_3$ on $V_X(T,3)$ in $\cC$ that \textcite[Section~6]{HRW2008} consider, the generators have more than three distinct eigenvalues, so these results do not apply. In general, density depends on the relative position of the eigenspaces of
different generators, which the modular data does not determine. This information is contained in the associators ($F$-symbols). With respect to bases given by fusion trees, the first standard generator $\sigma_1$ of $B_n$ acts diagonally by braidings of $X$ with itself ($R$-symbols), and the other generators are obtained from such diagonal matrices by conjugation with matrices of associators, see \Autoref{sec:matrices}.

M\"aurer, Vercleyen, and I recently computed the complete
$F$-symbols and $R$-symbols of the Drinfeld center of $\cH_3$ \parencite{MTV2026} with the algorithm of M\"aurer and me \parencite{MT2026} for the center
of a fusion category, implemented in our Julia package TensorCategories.jl
\parencite{TensorCategories2026}, which is based on the open source computer algebra system OSCAR \parencite{Oscar2026,Oscar2025}. With these, the braid group representations can be written down explicitly for every~$n$.

The noninvertible simple objects of
$\cH_3$ have dimension $d=(3+\sqrt{13})/2$, so $d^2=1+3d$. The center $\cC$
has twelve simple objects
\parencite{Izumi2001}. Their dimensions are
\[
 1,\qquad 1+3d,\qquad 2+3d\ \ (\text{four times}),\qquad
 3d\ \ (\text{six times}).
\]
The six objects of dimension $3d$ are the smallest nontrivial ones. We denote
the set of these objects by $\mus$. Since
\[
 (3d)^2=9+27d\notin\ZZ,
\]
they should be braiding universal. We prove this, and more.

Universality concerns one space at a time: if $V_X(T,n)$ is irreducible, every unitary operator
on it can be approximated by a braid, up to a phase, but the braid may depend on $T$. Can a single braid
approximate prescribed operators on all twelve spaces at once? For $n=4$, these spaces are of dimensions
\[
 10,\qquad 72,\qquad 75,\qquad 76\ \ (\text{four times}),\qquad 80,\qquad 90\ \ (\text{four times}).
\]
Let $G_{X,n}$ be the closure of the image of $B_n$ in $\prod_T\U(V_X(T,n))$, where $T$ runs over the simple objects. It
consists of the tuples $(A_T)_T$ that can be approximated simultaneously by a single braid,
without a phase. \Textcite[after Definition~5.3]{RW2018} mention this ``subtlety''. Density on
the individual spaces does not determine $G_{X,n}$: the diagonal in $\SU(m)\times\SU(m)$ projects onto
both factors, but the two operators cannot be chosen independently. We show that, up to finitely many connected components, $G_{X,n}$ is as large as possible:

\begin{theorem}\label{thm:main}
Let $X\in\mus$ and $n\ge4$. Then $V_X(T,n)$ is nonzero for every simple object $T$ of $\cC$, and the identity component of $G_{X,n}$ is
\[
 G_{X,n}^\circ=\prod_T\SU(V_X(T,n)).
\]
In particular, the image of $B_n$ in $\prod_T\PU(V_X(T,n))$ is dense, and all six objects in $\mus$ are braiding universal.
\end{theorem}

The density follows since $\SU(V)$ maps onto $\PU(V)$. Projecting to one factor, the image of $B_n$ in $\PU(V_X(T,n))$ is dense for every $T$.
So, for $n\ge4$ the spaces $V_X(T,n)$ are irreducible as
representations of $B_n$, and in the definition of braiding universality we need not pass to constituents.

\subsection*{The general theorem}
Explicit matrices give the representations for one $n$ at a time, but \Autoref{thm:main} is about all $n\ge4$. Its proof is based on the following general theorem, which reduces
the problem to three and four strands. The spaces $V_X(T,n)$ and the groups $G_{X,n}$ are defined for
any simple object $X$ of a unitary braided fusion category. For a simple object $S$, we view $\SU(V_X(S,n))$ as the subgroup of
$\prod_T\U(V_X(T,n))$ that acts trivially on $V_X(T,n)$ for all simple objects $T\not\simeq S$. If a simple object $T$ occurs exactly once in $S\otimes X$, then
$V_X(S,n-1)$ is a subspace of $V_X(T,n)$ by writing $X^{\otimes n}=X^{\otimes(n-1)}\otimes X$.

\begin{theorem}\label{thm:induction}
Let $\cC$ be a unitary braided fusion category and let $X$ be a self-dual simple object of $\cC$. Suppose that every simple object of $\cC$ occurs in
$X^{\otimes3}$, and that every simple object occurs at most once in $S\otimes X$ for every simple object $S$. Suppose moreover that there is a set $\mathcal S$ of simple objects such that:
\begin{enumerate}
\item\label{cond:three} \emph{(Start)} If $S\in\mathcal S$, then $\dim V_X(S,3)\ge3$ and $G_{X,3}$ contains $\SU(V_X(S,3))$.
\item\label{cond:overlap} \emph{(Connection)} For every simple object $T$ there is $S\in\mathcal S$ such that $T$ occurs in $S\otimes X$ and the subspace $\sigma_3V_X(S,3)$ of $V_X(T,4)$ is
not orthogonal to $V_X(S,3)$.
\item\label{cond:four} \emph{(Separation)} The representations $V_X(T,4)$ of $B_4$, for $T$ simple, are irreducible and pairwise non-isomorphic for non-isomorphic $T$.
\end{enumerate}
Then
\begin{equation}\label{eq:claim}
 G_{X,n}^\circ=\prod_T\SU(V_X(T,n))\quad\text{for all }n\ge4 .
\end{equation}
\end{theorem}

Condition (\ref{cond:three}) is the claim \eqref{eq:claim} on three strands, restricted to the spaces $V_X(S,3)$ with $S\in\mathcal S$. On four strands, $V_X(S,3)$ is a subspace of $V_X(T,4)$ whenever $T$ occurs in $S\otimes X$, and by
condition (\ref{cond:overlap}) every $V_X(T,4)$ contains such a subspace for some $S\in\mathcal S$. If all operators of determinant one on a subspace $W$ of dimension at least three can be
approximated, and if the braid group moves $W$ around enough, then the same holds on the whole space. Condition (\ref{cond:overlap}) says that $\sigma_3$ does not move $W$ orthogonally
away from itself, and condition (\ref{cond:four}) ensures that the translates of $W$ fill the whole space and that different spaces $V_X(T,4)$ can be treated independently. On $n\ge5$
strands, every space $V_X(S,n-1)$ can serve as a start in the same way, so the argument continues by itself from $n-1$ to $n$ strands. We give the proof in \Autoref{sec:all-strands}. We formalized \Autoref{thm:induction} and the lemmas of \Autoref{sec:all-strands} in Lean \parencite{Lean4}, based on Mathlib \parencite{Mathlib2020}, see \parencite[Manual]{LeanFormalizations2026}.

The three conditions are about finitely many representations. Unlike the classification results above, they do not restrict the eigenvalues of the generators. Conditions (\ref{cond:overlap}) and (\ref{cond:four}) can be checked by linear algebra if
the matrices of the generators of $B_3$ and $B_4$ are known. For condition (\ref{cond:three}) we give a criterion in \Autoref{lem:start} which, except for an infinitude statement, can also be checked by linear algebra. With the $F$-symbols and $R$-symbols we compute the matrices
and verify all three conditions for one object $X\in\mus$ and a set $\mathcal S$ with two elements, for which $V_X(S,3)$ is of dimension seven and ten, respectively. For infinitude, we compute the trace of a suitable braid (\Autoref{sec:verification}). The functions we need for these computations, in particular the
construction of the braid group representations, are now available
in TensorCategories.jl for general braided categories.

\Autoref{thm:induction} then gives \eqref{eq:claim} for this object $X$. Since every simple object occurs in $X^{\otimes3}$, it also occurs in $X^{\otimes n}$ for all $n\ge3$, so the spaces $V_X(T,n)$ are nonzero. This proves \Autoref{thm:main} for $X$.
The six objects in $\mus$ are Galois conjugate, and this gives the theorem for all of them (\Autoref{sec:galois}). The remaining five nontrivial simple objects of $\cC$ have squared dimensions $10+33d$ and $13+39d$, which are not integers either. But tensoring with them is not multiplicity-free, so \Autoref{thm:induction} does not apply, see \Autoref{rem:hypotheses}. I do not know whether they are braiding universal.

Extending density from a subspace to the whole space is a standard strategy. It was used
for the Jones representations by \textcite{FLW2002}, \textcite{AharonovArad2011},
and \textcite{Kuperberg2011}, and by \textcite{KuperbergMing2018} to prove Zariski density of representations of pure
braid groups for transcendental parameters. Inductions over the number of tensor factors that give density on all multiplicity spaces at once were carried out for exchange interactions on qubits by \textcite{KempeBaconLidarWhaley2001} and for $\SU(d)$-invariant gates on qudits by \textcite[Section~V]{HulseLiuMarvian2024}. In \Autoref{thm:induction}, density is needed only on some of the spaces on three strands. The
other spaces on three strands only have to be separated from these as in (\ref{cond:three}), and on four strands only
conditions (\ref{cond:overlap}) and (\ref{cond:four}) are needed. I am not aware of a similar theorem for braided categories in the literature.

\begin{remark}\label{rem:determinants}
\Autoref{thm:main} also determines $G_{X,n}$ itself. The standard generators
$\sigma_i$ of $B_n$ are conjugate, so they have the same determinant on
$V_X(T,n)$. Let $\delta_{X,n}\in\U(1)^{12}$ be the vector of these twelve
determinants. If $b\in B_n$ has exponent sum $k$, the determinants of $b$ are
given by the vector $\delta_{X,n}^k$, with the same $k$ for all $T$. The group $\langle\delta_{X,n}\rangle$ is finite since the eigenvalues of $\sigma_1$ are roots of unity, see \Autoref{sec:setup}. Together with \Autoref{thm:main}, this shows that $G_{X,n}$ consists of all tuples $(A_T)_T$ in $\prod_T\U(V_X(T,n))$ such that
\[
 (\det A_T)_T\in\langle\delta_{X,n}\rangle .
\]
One can show with the $R$-symbols and the fusion rules that $\langle\delta_{X,n}\rangle$ is cyclic of order $26$ for all $n\ge4$. Hence, $G_{X,n}$ has exactly $26$
connected components.
\end{remark}

\begin{remark}\label{rem:universality}
The definition of braiding universality uses irreducible constituents since the spaces $V_X(T,n)$ need not be irreducible. For example, the
center $\cZ(\mathrm{Vec}_{S_3})$ contains $\mathrm{Rep}(S_3)$ with its symmetric braiding as a braided fusion subcategory
\parencite[Proposition~8.23.11]{EGNO2015}. For the two-dimensional simple representation $X=T$ of $S_3$, the space
$V_X(T,3)$ is three-dimensional, and $B_3$ acts on it through $S_3$. Since the irreducible representations of $S_3$ are
of dimension at most two, $V_X(T,3)$ is reducible. Braids cannot mix different irreducible constituents, so density on
each of them is the most one can ask for.

\Textcite[Definition~5.3]{RW2018} ask for density in $\SU(W)$. Since the image of $B_n$ need not lie in $\SU(W)$,
this is to be read after multiplying the generators of $B_n$ by a common scalar so that it does. Such a scalar exists
since the $\sigma_i$ are conjugate in $B_n$ and therefore have the same determinant on $W$. The normalization does not
change the image in $\PU(W)$, and a subgroup $\Gamma\subseteq\SU(W)$ is dense in $\SU(W)$ if and only if it is dense in
$\PU(W)$. Indeed, let $G$ be the closure of $\Gamma$. If $G=\SU(W)$, then $\Gamma$ is dense in $\PU(W)$, since $\SU(W)$
maps onto $\PU(W)$. Conversely, if $\Gamma$ is dense in $\PU(W)$, then, since $G$ is compact, every element of $\U(W)$
is a scalar multiple of an element of $G$. Scalars cancel in commutators, so $\SU(W)=[\U(W),\U(W)]\subseteq G$.
\end{remark}

\subsection*{AI disclosure}
The results of this paper and their proofs are due to AI, and so is the first draft of the text. While developing TensorCategories.jl with OpenAI Codex (gpt-6.1-sol), I asked it whether there is a problem that our explicit data for the Haagerup center could solve. It proposed braiding universality and wrote a draft with the results and proofs. I could not follow the argument. I had Claude Code (claude-opus-5-5) simplify it until I could, and then revise the paper over many rounds following my questions and instructions. \Autoref{thm:induction} did not exist in this form at first: I asked which properties the individual computations use, and Claude Code isolated them, formulated the theorem and proved it. I went through the original code for the computations step by step and proposed simplifications. In doing so, I noticed that the arguments in \Autoref{sec:computations} used unitarity imprecisely, since the computed representations are not unitary. I had Claude Code make this precise with \Autoref{lem:transport} on transport under a braided equivalence, which allows using the Drinfeld center instead of the unitary center. I also had Claude Code formalize \Autoref{thm:induction} and the lemmas of \Autoref{sec:all-strands} in Lean. I take full responsibility for the paper.

\subsection*{Acknowledgements}
This work is a contribution to the SFB-TRR 195 ``Symbolic Tools in Mathematics
and their Application'' of the German Research Foundation (DFG), Project-ID
286237555.

\section{Proof of the general theorem}\label{sec:all-strands}

We use tensor categories as presented by \textcite{EGNO2015} and recall what we need beyond this.

\subsection{Unitary categories and braid representations}\label{sec:setup}

A fusion category $\cC$ over $\CC$ is called \emph{unitary} if it is equipped with
conjugate-linear maps
\[
 \Hom_{\cC}(P,Q)\longrightarrow\Hom_{\cC}(Q,P),\qquad f\longmapsto f^\dagger,
\]
satisfying $(f^\dagger)^\dagger=f$, $(fg)^\dagger=g^\dagger f^\dagger$, and
$(f\otimes g)^\dagger=f^\dagger\otimes g^\dagger$, such that the endomorphism
algebras are $C^*$-algebras, $f^\dagger f$ is a positive element for every
morphism $f$ and is nonzero if $f\ne0$, and the associators and unit
constraints are unitary. Here, an isomorphism $f$ is called unitary if $f^{-1}=f^\dagger$. A
unitary \emph{braided} fusion category is in addition equipped with a braiding
that is unitary.

Let $\cC$ be a unitary braided fusion category over $\CC$ with braiding
$c$. We write $\IrrC$ for a set of representatives of the simple objects and
put
\[
 N_{P,Q}^T=\dim_{\CC}\Hom_{\cC}(T,P\otimes Q)
\]
for $P,Q,T\in\IrrC$. This is the multiplicity of $T$ in $P\otimes Q$. Let $X$ be a simple object, and let $n\ge2$ throughout. For $T\in\IrrC$
let $V_X(T,n)=\Hom_{\cC}(T,X^{\otimes n})$ be the multiplicity space of $T$ in $X^{\otimes n}$. We suppress associators. The automorphisms
\[
 u_i=\id_X^{\otimes(i-1)}\otimes c_{X,X}\otimes\id_X^{\otimes(n-i-1)},
 \qquad 1\le i<n,
\]
of $X^{\otimes n}$ satisfy the braid relations, so there is a representation
\[
 \rho^X_{T,n}\colon B_n\longrightarrow\GL(V_X(T,n)),\qquad
 \rho^X_{T,n}(\sigma_i)(f)=u_i\circ f,
\]
where $\sigma_i$ are the standard generators of $B_n$. Since $T$ is simple,
\[
 f^\dagger g=\langle f,g\rangle\id_T
\]
defines a positive definite Hermitian form on $V_X(T,n)$. The $u_i$ are
unitary, so the representation takes values in the unitary group
$\U(V_X(T,n))$ of this form.

Since $\cC$ is unitary, it has a canonical spherical structure, for which the dimensions of the simple objects
are the Frobenius--Perron dimensions
\parencite[Remark~9.4.7 and Proposition~9.5.1]{EGNO2015}. We equip $\cC$ with it. So, $\cC$ is pre-modular
\parencite[see][Definition~8.13.1]{EGNO2015}, in particular it has a twist $\theta$
\parencite[see][(8.35) and Proposition~8.10.12]{EGNO2015}. It satisfies
\begin{equation}\label{eq:balancing}
 \theta_{P\otimes Q}=(\theta_P\otimes\theta_Q)c_{Q,P}c_{P,Q}
\end{equation}
for all objects $P,Q$ of $\cC$, see \textcite[Definition~8.10.1]{EGNO2015}. For a simple object $S$, the
automorphism $\theta_S$ is a scalar multiple of $\id_S$, and we denote this scalar also by $\theta_S$. By
\eqref{eq:balancing} for $P=Q=X$, we have $c_{X,X}^2=\theta_X^{-2}\theta_{X\otimes X}$. Let $S\in\IrrC$ and
$\iota\in\Hom_{\cC}(S,X\otimes X)$. By naturality of $\theta$, we have $\theta_{X\otimes X}\circ\iota=\iota\circ\theta_S=\theta_S\iota$,
and hence $c_{X,X}^2\circ\iota=\theta_S\theta_X^{-2}\iota$. Since $\cC$ is semisimple, the maps
$(\iota,g)\mapsto(\iota\otimes\id_X^{\otimes(n-2)})\circ g$ give an isomorphism
\[
 V_X(T,n)\cong\bigoplus_{S\in\IrrC}\Hom_{\cC}(S,X\otimes X)\otimes\Hom_{\cC}(T,S\otimes X^{\otimes(n-2)}),
\]
which decomposes $V_X(T,n)$ according to the constituents $S$ of the first two factors $X\otimes X$. Since
$u_1^2=c_{X,X}^2\otimes\id_X^{\otimes(n-2)}$, the element $\sigma_1^2$ acts on the summand of $S$ by
\[
 u_1^2\circ(\iota\otimes\id_X^{\otimes(n-2)})\circ g=(c_{X,X}^2\circ\iota\otimes\id_X^{\otimes(n-2)})\circ g
 =\theta_S\theta_X^{-2}\,(\iota\otimes\id_X^{\otimes(n-2)})\circ g .
\]
Hence, every eigenvalue $\lambda$ of
$\sigma_1$ acting on $V_X(T,n)$ satisfies $\lambda^2=\theta_S\theta_X^{-2}$ for a constituent $S$ of $X\otimes X$. Twists of simple objects, in
particular $\theta_S$ and $\theta_X$, are roots of unity by Vafa's theorem \parencite[Corollary~8.18.2(i)]{EGNO2015}. So,
$\lambda$ is a root of unity. The $\sigma_i$ are conjugate in $B_n$, so the same holds for all of them, and the determinant takes
only finitely many values on the image of $B_n$.

\subsection{Restriction to fewer strands}\label{sec:restriction}

For the rest of this section, let $X$ be a self-dual simple object of a unitary braided
fusion category $\cC$ such that every simple object of $\cC$ occurs in $X^{\otimes3}$ and such that $N_{S,X}^T\le1$ for all $S,T\in\IrrC$. These are the
general assumptions of \Autoref{thm:induction}. We write $V(T,n)=V_X(T,n)$
and $G_n=G_{X,n}$ for the closure of the image of $B_n$ in
$\prod_T\U(V(T,n))$, where $T$ runs over $\IrrC$.

The
restriction of $V(T,n)$ to the braid group $B_{n-1}$ on the first $n-1$ strands is
\begin{equation}\label{eq:branching-general}
 V(T,n)\big|_{B_{n-1}}\simeq\bigoplus_S V(S,n-1)\otimes\Hom_{\cC}(T,S\otimes X) .
\end{equation}
Indeed, every morphism
$T\to X^{\otimes(n-1)}\otimes X$ is a sum of morphisms $(f\otimes\id_X)\circ g$ with
$f\in V(S,n-1)$ and $g\in\Hom_{\cC}(T,S\otimes X)$, and $B_{n-1}$ acts only on $f$.
Here we use the assumption $N_{S,X}^T\le1$, by which this becomes
\begin{equation}\label{eq:branching}
 V(T,n)\big|_{B_{n-1}}\simeq\bigoplus_S V(S,n-1) ,
\end{equation}
where $S$ runs over all simple objects with $N_{S,X}^T=1$, and each $V(S,n-1)$ occurs at
most once. The decomposition is orthogonal: if $S\ne S'$, then $f^\dagger f'=0$ for
$f\in V(S,n-1)$ and $f'\in V(S',n-1)$. If $N_{S,X}^T=1$, we consider $V(S,n-1)$ as a subspace of $V(T,n)$.

\subsection{Overview of the proof}

Let $A_n=\End_{\cC}(X^{\otimes n})$. Since $\cC$ is semisimple, we have an
isomorphism of $\CC$-algebras
\begin{equation}\label{eq:blocks-of-A}
 A_n\simeq\prod_{T}\End_{\CC}(V(T,n)) .
\end{equation}
For a finite-dimensional vector space $V$ let $\mathfrak{sl}(V)\subseteq\End(V)$ be the space of endomorphisms of trace zero. If a group acts linearly on $V$, it acts on both spaces by conjugation. Let $\mathfrak l_n$ be the complexified Lie algebra of the compact Lie group $G_n$; we recall the relevant facts in \Autoref{sec:lie}. This is a Lie subalgebra of $A_n$. Let $\mathcal E_n\subseteq A_n$ be the associative algebra with unit which is generated by
$[\mathfrak l_n,\mathfrak l_n]$. The proof of \Autoref{thm:induction} consists of three steps.

The first step translates condition~(\ref{cond:three}) into Lie algebras: $\mathfrak l_3$ contains $\mathfrak{sl}(V(S,3))$ for $S\in\mathcal S$, acting by zero on $V(T,3)$ for $T\ne S$. In \Autoref{sec:start} we show how condition~(\ref{cond:three}) can be checked by representation theory.

The second step, \Autoref{lem:generated}, shows that $\mathcal E_n=A_n$ for $n\ge4$. For $n\ge5$, this follows by induction: $\mathcal E_n$ contains the image of $B_{n-1}$ and is stable under conjugation by braids, so it contains the image of $B_n$, and the braids span $A_n$ by condition~(\ref{cond:four}) and rigidity (\Autoref{lem:span}). For $n=4$, we only know something about the spaces $V(S,3)$ with $S\in\mathcal S$ on three strands, and condition~(\ref{cond:overlap}) is needed to see that
$\sigma_3$ connects the summands in \eqref{eq:branching}.

The last step, \Autoref{lem:lie}, is about Lie algebras only. The equality $\mathcal E_n=A_n$ alone does not imply that $\mathfrak l_n$ is as large as possible: the Lie algebra $\mathfrak{so}(V)$
also generates $\End(V)$ as an associative algebra if $\dim V\ge3$. But $\mathfrak l_n$ also contains $\mathfrak{sl}(W)$ for subspaces $W$ coming from $n-1$ strands: for $n=4$ by the first step, and for $n\ge5$ by induction.
We show that both properties together are enough.

\subsection{The span of the braids}\label{sec:irreducible}

Let $\mathcal B_n\subseteq A_n$ be the linear span of the image of $B_n$. This is
a subalgebra. If $\mathcal B_n=A_n$, then it follows from
\eqref{eq:blocks-of-A} that the nonzero spaces among the $V(T,n)$ are irreducible
and pairwise non-isomorphic as representations of $B_n$. Conversely, if this
holds, then $\mathcal B_n=A_n$ by the density theorem for finite-dimensional
semisimple representations \parencite[Theorem~3.2.2]{EGHLSVY2011}. The following lemma
shows that this is preserved when we add strands. For quantum groups, similar statements are due to Wenzl
\parencite[Proposition~4.10]{Wenzl2003}, \parencite[Proposition~2.2]{Wenzl2012}.

\begin{lemma}\label{lem:span}
If $\mathcal B_4=A_4$, then $\mathcal B_n=A_n$ for all $n\ge4$.
\end{lemma}

\begin{proof}
Since $X$ is simple and self-dual, we have
\[
 \Hom_{\cC}(\mathbf1,X\otimes X)\simeq\Hom_{\cC}(X^*,X)\simeq\End_{\cC}(X)=\CC,
\]
so $\mathbf1$ occurs exactly once in $X\otimes X$. Let $b\colon\mathbf1\to X\otimes X$ be a nonzero morphism and let
$e\in A_2$ be the projection onto this summand. Then $e=\mu\,bb^\dagger$ for some
$\mu\ne0$. Since $\mathcal B_4=A_4$, the element $\id_{X^{\otimes2}}\otimes e\in A_4$
is a linear combination of braids. Placing $n-4$ additional strands to
the left, we see that
\[
 e_n=\id_{X^{\otimes(n-2)}}\otimes e\in\mathcal B_n
\]
for all $n\ge4$.

Now, let $n\ge5$ and suppose that $\mathcal B_{n-1}=A_{n-1}$. Let
$U=X^{\otimes(n-2)}$. First, we show that every endomorphism of $X^{\otimes n}$
is a sum of endomorphisms which factor through $U$. By
\eqref{eq:blocks-of-A} it is enough to show that every simple object $T$ occurs
in $U$. By assumption, this holds for $n=5$. In general, if every simple object occurs
in $X^{\otimes k}$, then it also occurs in $X^{\otimes(k+1)}$: choose a
simple constituent $S$ of $T\otimes X^*$. Then
$\Hom_{\cC}(S\otimes X,T)\simeq\Hom_{\cC}(S,T\otimes X^*)\ne0$, so $T$ is a
constituent of $S\otimes X$, and $S$ is a constituent of $X^{\otimes k}$.

So, every endomorphism of $X^{\otimes n}$ is a sum of endomorphisms of the form
\[
 X^{\otimes n}=U\otimes X\otimes X\xrightarrow{\ g\ }U\xrightarrow{\ f\ }
 U\otimes X\otimes X ,
\]
and it remains to show that $fg\in\mathcal B_n$. Since $X$ is self-dual, $b$ and $b^\dagger$ are, up to
scalars, coevaluation and evaluation morphisms for $X$ after an identification
$X^*\simeq X$. By rigidity
\parencite[Proposition~2.10.8]{EGNO2015}, the maps
\begin{align*}
 \End_{\cC}(U\otimes X)&\longrightarrow\Hom_{\cC}(U,U\otimes X\otimes X),
 &a&\longmapsto(a\otimes\id_X)(\id_U\otimes b),\\
 \End_{\cC}(U\otimes X)&\longrightarrow\Hom_{\cC}(U\otimes X\otimes X,U),
 &a&\longmapsto(\id_U\otimes b^\dagger)(a\otimes\id_X),
\end{align*}
are bijective. Hence, there are $a,a'\in\End_{\cC}(U\otimes X)=A_{n-1}$ such that
\[
 fg=(a\otimes\id_X)(\id_U\otimes bb^\dagger)(a'\otimes\id_X)
 =\mu^{-1}(a\otimes\id_X)\,e_n\,(a'\otimes\id_X) .
\]
Since $A_{n-1}=\mathcal B_{n-1}$, the elements $a\otimes\id_X$ and
$a'\otimes\id_X$ are linear combinations of braids on the first $n-1$ strands. Since
$e_n\in\mathcal B_n$, it follows that $fg\in\mathcal B_n$.
\end{proof}

\subsection{Closed subgroups of unitary groups}\label{sec:lie}

We recall some basic facts about compact Lie groups. Let $V$ be a finite-dimensional Hermitian space and let
$\mathfrak u(V)$ be the Lie algebra of skew-Hermitian endomorphisms of $V$, with
the commutator as bracket. Let $G\subseteq\U(V)$ be a closed subgroup. Then $G$ is
a compact Lie group with Lie algebra
\[
 \mathfrak g=\{Z\in\mathfrak u(V)\mid\exp(tZ)\in G\text{ for all }t\in\RR\} .
\]
The identity component $G^\circ$ is generated by the elements $\exp(Z)$ with
$Z\in\mathfrak g$ and is of finite index in $G$. In particular, $G$ is finite if and only
if $\mathfrak g=0$. The group $G$ acts on $\mathfrak g$ by conjugation. A
surjective morphism of compact Lie groups induces a surjective morphism of Lie
algebras.

\Autoref{lem:lie} below uses the representation theory of $\mathfrak{sl}(W)$ and associative algebras generated by Lie algebras, so we work with complex Lie algebras. Let
\[
 \mathfrak g_{\CC}=\mathfrak g+i\mathfrak g\subseteq\End(V) .
\]
This is a complex Lie algebra which is stable under the adjoint
$Z\mapsto Z^\dagger$, and
$\mathfrak g_{\CC}\cap\mathfrak u(V)=\mathfrak g$. Let
$\mathfrak{su}(V)=\mathfrak{sl}(V)\cap\mathfrak u(V)$. Then
\begin{equation}\label{eq:su-sl}
 \SU(V)\subseteq G\iff\mathfrak{su}(V)\subseteq\mathfrak g
 \iff\mathfrak{sl}(V)\subseteq\mathfrak g_{\CC} .
\end{equation}

We will use this in the following situation. Let $V_1,\ldots,V_a$ be Hermitian spaces and let
$G\subseteq\prod_j\U(V_j)$ be a closed subgroup. We consider $\prod_j\U(V_j)$ as a subgroup of the unitary group of
$\bigoplus_jV_j$. Then $\mathfrak g$ and $\mathfrak g_{\CC}$ are contained in $\prod_j\End(V_j)$, and
we have
\begin{equation}\label{eq:su-product}
 \prod_j\SU(V_j)\subseteq G\iff\prod_j\mathfrak{sl}(V_j)\subseteq\mathfrak g_{\CC}
\end{equation}
by the same argument as in \eqref{eq:su-sl}. Here and below, $\mathfrak{sl}(V_j)$ acts by zero on $V_i$ for $i\ne j$.

This applies to $G_n$ and its complexified Lie algebra $\mathfrak l_n$. By \eqref{eq:blocks-of-A}, $\mathfrak l_n$ is a Lie subalgebra of
$A_n$, and it is stable under conjugation by $G_n$, in particular by the image of $B_n$. We consider $A_{n-1}$ as a subalgebra of $A_n$, acting on the first
$n-1$ factors of $X^{\otimes n}$. By \eqref{eq:branching}, an element $(Z_S)_S$ of $A_{n-1}$ acts on $V(T,n)$ by $Z_S$
on the subspace $V(S,n-1)$, for all $S$ with $N_{S,X}^T=1$. The image of $B_{n-1}$ is contained in the image of $B_n$. Hence,
$G_{n-1}\subseteq G_n$ and $\mathfrak l_{n-1}\subseteq\mathfrak l_n$.

\subsection{The generated algebra}\label{sec:generated}

From now on we assume that the conditions (\ref{cond:three}), (\ref{cond:overlap}), and (\ref{cond:four}) of \Autoref{thm:induction} are satisfied. Let $S\in\mathcal S$. By condition~(\ref{cond:three}), $G_3$ contains
the closed subgroup $\SU(V(S,3))$, acting trivially on $V(T,3)$ for all $T\ne S$. Its complexified Lie algebra is $\mathfrak{sl}(V(S,3))$, acting by zero on $V(T,3)$ for all $T\ne S$. Hence, $\mathfrak l_3$ contains $\mathfrak{sl}(V(S,3))$. Recall that $\mathcal E_n$ is the subalgebra of $A_n$
generated by $[\mathfrak l_n,\mathfrak l_n]$. Since $\mathfrak l_n$ is stable under conjugation by braids and under the adjoint, the same holds for $\mathcal E_n$.

\begin{lemma}\label{lem:generated}
We have $\mathcal E_n=A_n$ for all $n\ge4$.
\end{lemma}

\begin{proof}
Let $n=4$. Since $\mathcal E_4$ is stable under the adjoint, the spaces $V(T,4)$ are semisimple $\mathcal E_4$-modules. By the density theorem, it is enough to show that they are irreducible and
pairwise non-isomorphic as $\mathcal E_4$-modules. Let $R,T\in\IrrC$ and let $\mathcal I$ be the space of all $\mathcal E_4$-linear maps $f\colon V(R,4)\to V(T,4)$. We have to show that
$\mathcal I=0$ if $R\ne T$, and that $\mathcal I$ consists of the scalars if $R=T$. By condition~(\ref{cond:four}), it is enough to show that all $f\in\mathcal I$ are $B_4$-linear.

Since $\mathcal E_4$ is stable under conjugation by braids, $B_4$ acts on $\mathcal I$ by $f\mapsto\beta f\beta^{-1}$, and we have to show that this action is trivial. Choose
$S\in\mathcal S$ for $R$ as in condition~(\ref{cond:overlap}) and let $W=V(S,3)\subseteq V(R,4)$. As we have seen above, $\mathfrak l_3\subseteq\mathfrak l_4$ contains
$\mathfrak{sl}(W)=[\mathfrak{sl}(W),\mathfrak{sl}(W)]$. The associative algebra generated by $\mathfrak{sl}(W)$ is $\End(W)$. Hence, $\mathcal E_4$ contains $\End(W)$, acting on all $V(T',4)$ with
$N_{S,X}^{T'}=1$ by acting on the subspace $W$ and by zero on its orthogonal complement, and by zero on all other $V(T',4)$. Let $p\in\mathcal E_4$ be the identity of $\End(W)$.

Let $f\in\mathcal I$. Since $f$ commutes with $p$, it maps $W=pV(R,4)$ to $pV(T,4)$, which is equal to $W$ or zero. In the first case, $f$ commutes with $\End(W)$, so
$f|_W=\lambda(f)\id_W$ for some $\lambda(f)\in\CC$. In the second case, let $\lambda(f)=0$. Let
$\mathcal I_0$ be the kernel of $\lambda\colon\mathcal I\to\CC$, i.e., the space of all $f\in\mathcal I$ with $f|_W=0$. The generators $\sigma_1$ and $\sigma_2$ act on $W\subseteq V(R,4)$ and $W\subseteq V(T,4)$ by the same operators, so $\lambda(\sigma_if\sigma_i^{-1})=\lambda(f)$ for
$i=1,2$. Let $f\in\mathcal I_0$ and $f'=\sigma_3f\sigma_3^{-1}$. If $pV(T,4)=W$, we have
\[
 \lambda(f')\,p\sigma_3p=pf'\sigma_3p=p\sigma_3fp=0
\]
on $V(R,4)$. By the choice of $S$, the operator $p\sigma_3p$ on $V(R,4)$ is nonzero. So, $\lambda(f')=0$. Hence, $\mathcal I_0$ is stable under $B_4$. It follows that every $f\in\mathcal I_0$
vanishes on $\beta W$ for all $\beta\in B_4$. These subspaces span $V(R,4)$ by irreducibility. So, $\mathcal I_0=0$, i.e., $\lambda$ is injective. Therefore, $\mathcal I$ is at most one-dimensional, so
$B_4$ acts on it by a character, and $\sigma_1$ acts trivially since $\lambda$ is injective and invariant under $\sigma_1$. Since the $\sigma_i$ are conjugate in $B_4$, the action is trivial.

Now, let $n\ge5$ and suppose that $\mathcal E_{n-1}=A_{n-1}$. Since $\mathfrak l_{n-1}\subseteq\mathfrak l_n$, the algebra $\mathcal E_n$ contains $A_{n-1}$. In particular, it contains the images of
$\sigma_1,\ldots,\sigma_{n-2}$. In $B_n$, the generator $\sigma_{n-1}$ is conjugate to $\sigma_1$. Since $\mathcal E_n$ is stable under conjugation by braids, it contains the image of
$\sigma_{n-1}$ as well. So, $\mathcal E_n$ contains $\mathcal B_n$. By condition~(\ref{cond:four}) we have $\mathcal B_4=A_4$, and hence $\mathcal B_n=A_n$ by \Autoref{lem:span}.
\end{proof}

\subsection{From the algebra to the Lie algebra}\label{sec:proof}

Results of the following kind for a single space are the bridge lemma by \textcite[Lemma~4.1]{AharonovArad2011}, where one starts with two
complementary subspaces, a theorem by \textcite[Theorem~7.4]{KuperbergMing2018} for irreducible connected groups, and a lemma by \textcite[Lemma~2]{HulseLiuMarvian2024}, which is the following lemma for a single space, stated for groups.

\begin{lemma}\label{lem:lie}
Let $V_1,\ldots,V_a$ be finite-dimensional Hermitian spaces and let $\mathfrak l\subseteq A=\prod_j\End(V_j)$ be a complex Lie subalgebra which is stable under the adjoint. Suppose that
$[\mathfrak l,\mathfrak l]$ generates $A$ as an associative algebra with unit. Let $W$ be a Hermitian space of dimension at least three, and for all $j$ in a subset
$J\subseteq\{1,\ldots,a\}$ let $V_j=W\oplus U_j$ be an orthogonal decomposition. Suppose that $\mathfrak l$ contains $\mathfrak{sl}(W)$, acting on $W\subseteq V_j$ for all $j\in J$
simultaneously, and by zero on all $U_j$ and on all $V_j$ with $j\notin J$. Then $\mathfrak{sl}(V_j)\subseteq\mathfrak l$ for all $j\in J$.
\end{lemma}

\begin{proof}
Let $\mathfrak h=\mathfrak{sl}(W)\subseteq\mathfrak l$. We decompose $A$ under the commutator action of $\mathfrak h$. For $j\in J$ we have
\[
 \End(V_j)=\End(W)\oplus\Hom(U_j,W)\oplus\Hom(W,U_j)\oplus\End(U_j) .
\]
Here, $\End(W)$ is the sum of the irreducible representation $\mathfrak{sl}(W)$ and a trivial representation, $\Hom(U_j,W)=W\otimes U_j^*$ is a direct sum of copies of $W$, $\Hom(W,U_j)$ is a
direct sum of copies of $W^*$, and $\End(U_j)$ is a sum of trivial representations. For $j\notin J$, $\End(V_j)$ is a sum of trivial representations. Since $\dim W\ge3$, the irreducible representations
$\mathfrak{sl}(W)$, $W$, $W^*$ and the trivial one are pairwise non-isomorphic. Since $\mathfrak l$ is $\mathfrak h$-stable, and since the adjoint, which preserves $\mathfrak l$, maps $\Hom(U_j,W)$ onto $\Hom(W,U_j)$, it follows that
\[
 \mathfrak l=\mathfrak l_0\oplus\mathfrak l_1,\qquad\mathfrak l_1=\bigl(\Lambda\otimes\mathfrak{sl}(W)\bigr)\oplus\bigl(W\otimes P\bigr)\oplus\bigl(W\otimes P\bigr)^\dagger ,
\]
where $\Lambda\subseteq\CC^J$ and $P\subseteq\bigoplus_{j\in J}U_j^*$ are subspaces and $\mathfrak h$ acts trivially on $\mathfrak l_0$. Here, $(\lambda_j)_j\otimes x$ acts on
$W\subseteq V_j$ by $\lambda_jx$, and $w\otimes(p_j)_j$ is the map $u\mapsto p_j(u)w$ on $U_j$. We have to show that $\Lambda$ and $P$ are as large as possible.

To use that $[\mathfrak l,\mathfrak l]$ generates $A$, we read off $\Lambda$ and $P$ from a submodule of the right $A$-module $M=\bigoplus_{j\in J}V_j^*$, with $A$ acting on $V_j^*$ by composition. We have $V_j^*=W^*\oplus U_j^*$, so
\[
 M=\bigl(\CC^J\otimes W^*\bigr)\oplus\bigoplus_{j\in J}U_j^* .
\]
Let $M'=(\Lambda\otimes W^*)\oplus P\subseteq M$. We claim that $M'[\mathfrak l,\mathfrak l]\subseteq M'$.

First, we show that $M'$ is stable under $\mathfrak l_1$. Let $\lambda,\mu\in\Lambda$ and $p,q\in P$. We write $\lambda\mu$ and $\lambda p$ for the componentwise products. If $x,y\in\mathfrak{sl}(W)$, then
$[\lambda\otimes x,\mu\otimes y]=\lambda\mu\otimes[x,y]$. We choose $x,y$ with $[x,y]\ne0$ and see that $\lambda\mu\in\Lambda$. So,
$M'(\Lambda\otimes\mathfrak{sl}(W))\subseteq M'$. For $w\in W$ we have $[\lambda\otimes x,w\otimes p]=xw\otimes\lambda p$. We choose $xw\ne0$ and see that $\lambda p\in P$. So,
$M'(W\otimes P)\subseteq M'$, since $U_j^*$ is annihilated by $W\otimes P$. Finally, let $v,w\in W$ be orthogonal and nonzero. Then $(v\otimes q)^\dagger$ maps $W$ to $U_j$ and its kernel contains $w$. Hence,
$[w\otimes p,(v\otimes q)^\dagger]$ is equal to the product $(w\otimes p)(v\otimes q)^\dagger=\nu\otimes x$, where $\nu_j=\langle q_j,p_j\rangle$ with the induced Hermitian form on $U_j^*$ and $x=\langle v,-\rangle w\in\mathfrak{sl}(W)$. So,
$\nu\in\Lambda$. Since $p(v\otimes q)^\dagger=\nu\otimes\langle v,-\rangle$ for all $v\in W$, and since $W^*$ is annihilated by $(W\otimes P)^\dagger$, it follows that
$M'(W\otimes P)^\dagger\subseteq M'$.

Now, $[\mathfrak l_0,\mathfrak l_1]\subseteq\mathfrak l_1$, because the commutator with an element of $\mathfrak l_0$ is a morphism of representations of $\mathfrak h$ and preserves $\mathfrak l$. So, it
remains to show that $M'$ is stable under $[\mathfrak l_0,\mathfrak l_0]$. Let $Z\in\mathfrak l_0$. Since $Z$ commutes with $\mathfrak h$, it acts on $W\subseteq V_j$ by a scalar $c_j$ and preserves $U_j$. For
$p\in P$ and $w\in W$ we have $[w\otimes p,Z]=w\otimes(pZ-cp)\in\mathfrak l$. Hence, $P$ is stable under the operator $D_Z\colon p\mapsto pZ-cp$. Let $Z'\in\mathfrak l_0$ be another element with scalars $c'_j$. The multiplications with
$c$ and $c'$ commute with each other and with the action of $Z$ and $Z'$. Hence, $p[Z,Z']=D_{Z'}D_Zp-D_ZD_{Z'}p\in P$. Moreover, $[Z,Z']$ acts by zero on $W$. This proves the
claim.

Since $[\mathfrak l,\mathfrak l]$ generates $A$, the claim shows that $M'$ is an $A$-submodule of $M$. Since $\mathfrak h\subseteq\mathfrak l$, we have $(1,\ldots,1)\in\Lambda$. So, $M'$ contains an element for which all components in
$M=\bigoplus_{j\in J}V_j^*$ are nonzero. But the $V_j^*$ are irreducible and pairwise non-isomorphic $A$-modules. Hence, $M'=M$, i.e., $\Lambda=\CC^J$ and $P=\bigoplus_{j\in J}U_j^*$. So, for every
$j\in J$, $\mathfrak l$ contains $\mathfrak{sl}(W)$, $\Hom(U_j,W)$ and $\Hom(W,U_j)$, acting on $V_j$ and by zero on all $V_i$ with $i\ne j$. These generate the Lie algebra $\mathfrak{sl}(V_j)$.
\end{proof}

\begin{proof}[Proof of \Autoref{thm:induction}]
We show by induction that $\mathfrak{sl}(V(T,n))\subseteq\mathfrak l_n$ for all $n\ge4$ and all $T\in\IrrC$. By \Autoref{lem:generated}, we can apply \Autoref{lem:lie} to $\mathfrak l_n$. Let $n=4$ and choose $S\in\mathcal S$ for $T$ as in
condition~(\ref{cond:overlap}). As we have seen in \Autoref{sec:generated}, the Lie algebra $\mathfrak l_4\supseteq\mathfrak l_3$ contains $\mathfrak{sl}(W)$ for $W=V(S,3)$, acting on $V(T',4)$ as in \Autoref{lem:lie}, where $J$ is the set of
all $T'$ with $N_{S,X}^{T'}=1$. Since $T\in J$, the claim follows. In particular, $V(T,4)$ is of dimension at least three for all $T$. Every simple object $T$ occurs in $S\otimes X$ for some $S\in\IrrC$, as
shown in the proof of \Autoref{lem:span}. By \eqref{eq:branching} and induction on $n$, it follows that $V(T,n)$ is of dimension at least three for all $n\ge4$. Let $n\ge5$. By induction, $\mathfrak l_n\supseteq\mathfrak l_{n-1}$ contains $\mathfrak{sl}(W)$ for $W=V(S,n-1)$, where $S$ is chosen for $T$ as above. So, the
claim follows as before.

By \eqref{eq:su-product}, $G_n$ contains $\prod_T\SU(V(T,n))$. Since the determinant takes only finitely many values on the image of $B_n$ in every component (\Autoref{sec:setup}), this is the identity component of $G_n$.
\end{proof}

\begin{remark}\label{rem:hypotheses}
In the proof, Vafa's theorem is only used in the last sentence, to see that the determinants take only finitely many values. Without it, we still get $\prod_T\SU(V(T,n))\subseteq G_n$. Hence, the image of $B_n$ is dense
in $\prod_T\PU(V(T,n))$.

Self-duality of $X$ is used only in \Autoref{lem:span}, to pass from $\mathcal B_4=A_4$ to $\mathcal B_n=A_n$. Without it, the proof still gives the equality in \eqref{eq:claim} for all $n\ge4$ such that the representations $V(T,m)$ of $B_m$ are irreducible and pairwise non-isomorphic for $4\le m\le n$. That every simple object occurs in $X^{\otimes3}$ is also used only in \Autoref{lem:span}. If instead every simple object occurs in $X^{\otimes k}$ for some $k\ge3$, the same proof works with three and four strands replaced by $k$ and $k+1$ strands in conditions (\ref{cond:three})--(\ref{cond:four}), and $\sigma_3$ by $\sigma_k$, and gives the equality in \eqref{eq:claim} for all $n\ge k+1$. Multiplicity-freeness is used in \eqref{eq:branching} and in the proof of \Autoref{lem:generated}. If $T$ occurs twice in $S\otimes X$, then $W=V(S,3)$ occurs twice in $V(T,4)$, and an $\mathcal E_4$-linear endomorphism of $V(T,4)$ acts on the two copies by $\id_W\otimes g$ for a $2\times2$ matrix $g$, instead of a scalar. I do not know whether the argument can be adapted to this case.
\end{remark}

\subsection{A criterion for the start on three strands}\label{sec:start}

Condition~(\ref{cond:three}) concerns the closure $G_3$ of the image of $B_3$. The following lemma reduces it to the infinitude of the image of $B_3$ and to properties of the representations $\mathfrak{sl}(V(S,3))$ and $\End(V(T,3))$ of $B_3$, which can be checked by linear algebra.

\begin{lemma}\label{lem:start}
Let $S\in\IrrC$. Suppose that the image of $B_3$ in $\PU(V(S,3))$ is infinite, that the representation $\mathfrak{sl}(V(S,3))$ of $B_3$ is irreducible, and that it does not occur in
$\End(V(T,3))$ for any $T\ne S$. Then $\mathfrak{sl}(V(S,3))\subseteq\mathfrak l_3$, acting by zero on
$V(T,3)$ for all $T\ne S$. So, $G_3$ contains $\SU(V(S,3))$, acting trivially on $V(T,3)$ for all $T\ne S$.
\end{lemma}

\begin{proof}
Let $W=V(S,3)$. The projection of $G_3$ to $\U(W)$ is a closed subgroup $H$, and the projection of $\mathfrak l_3$ to $\End(W)$ is its complexified Lie
algebra. Suppose that this consists of scalars. Then $H^\circ$ consists of scalars, and since it is of finite index in $H$, the image of $H$ in $\PU(W)$ is finite. This is a
contradiction. Hence, the composition
\[
 \varphi\colon\mathfrak l_3\longrightarrow\End(W)=\CC\id_W\oplus\mathfrak{sl}(W)\longrightarrow\mathfrak{sl}(W)
\]
of the two projections is nonzero. It is a morphism of representations of $B_3$, which acts by conjugation, and $\mathfrak{sl}(W)$ is irreducible. So, $\varphi$ is surjective. The group
$B_3$ acts on $A_3$ by unitary operators with respect to the Hermitian form $(Y,Z)\mapsto\tr(Y^\dagger Z)$, so $A_3$ is semisimple. Hence, $\mathfrak l_3$ contains a
subrepresentation $\mathfrak a$ isomorphic to $\mathfrak{sl}(W)$. But $\mathfrak{sl}(W)$ occurs exactly once in $A_3=\prod_T\End_{\CC}(V(T,3))$, namely in $\End(W)$. Here, we use that it is
not isomorphic to the trivial representation $\CC\id_W$: since the image of $B_3$ in $\PU(W)$ is infinite, $\dim W\ge2$, so $\dim\mathfrak{sl}(W)>1$. So, $\mathfrak a=\mathfrak{sl}(W)$. The second claim follows as in
\eqref{eq:su-product}.
\end{proof}

By a classical criterion, the closure of an infinite group of unitary operators of determinant one on $V$ contains $\SU(V)$ if $\mathfrak{sl}(V)$ is irreducible
\parencite[Lemma~3.1]{Kuperberg2011}; see also \parencite[Lemma~3.4]{SawickiKarnas2017}. In terms of Zariski closures, this is a special case of Larsen's alternative \parencite[Theorem~1.1.6(1)]{Katz2004}. \Autoref{lem:start} is a version of this for several
spaces. To separate the spaces one often uses Goursat's lemma, see \textcite[proof of Lemma~4.4]{FLW2002} and \textcite[Lemma~3.5]{Kuperberg2011}. Here, it is enough that
$\mathfrak{sl}(V(S,3))$ occurs only once.

\subsection{Conditions under a braided equivalence}\label{sec:transport}

One source of unitary braided fusion categories are unitary centers. Let $\cA$ be a unitary fusion category. Its unitary center $\cZ^*(\cA)$ is the full subcategory of the Drinfeld center $\cZ(\cA)$ \parencite[Definition~7.13.1 and Proposition~8.5.1]{EGNO2015} of the objects whose half-braiding is unitary \parencite[Definition~6.1]{Muger2003}. It is a unitary braided fusion category, and the inclusion $\cZ^*(\cA)\to\cZ(\cA)$ is a $\CC$-linear equivalence of braided fusion categories \parencite[Lemma~6.2 and Theorem~6.4 with its proof]{Muger2003}. Along this equivalence, we identify the simple objects of $\cZ(\cA)$ with those of $\cZ^*(\cA)$. The assumptions of \Autoref{thm:induction} for $\cZ^*(\cA)$ can also be verified in $\cZ(\cA)$, without a unitary structure, by transport along this equivalence. We show this more generally for any braided equivalence. In \Autoref{sec:computations}, we apply this to the Haagerup fusion category, for which we have explicit data for its Drinfeld center but, so far, not for its unitary center. The matrices of the braid group representations computed from these data need not be unitary, but \Autoref{lem:transport} shows that this is no obstacle.

Let $\cD$ be a braided fusion category over $\CC$. For simple objects $X$ and $T$ of $\cD$, we define $V_X(T,n)=\Hom_{\cD}(T,X^{\otimes n})$ with its representation of $B_n$ as for $\cC$. If $N_{S,X}^T\le1$ for all simple objects $S$ and $T$, we have the decomposition \eqref{eq:branching} as before, and for $S$ with $N_{S,X}^T=1$ we let $\pi_S\colon V_X(T,n)\to V_X(S,n-1)$ be the projection along the other summands.

\begin{lemma}\label{lem:transport}
Let $\cC$ be a unitary braided fusion category, let $F\colon\cD\to\cC$ be a $\CC$-linear equivalence of braided fusion categories, and let $X$ be a simple object of $\cD$.
\begin{enumerate}
\item For every simple object $T$ of $\cD$, $F$ induces an isomorphism of representations of $B_n$ from $V_X(T,n)$ to $V_{F(X)}(F(T),n)$, which is compatible with \eqref{eq:branching-general}. The representations $V_X(T,n)$, $\End(V_X(T,n))$ and $\mathfrak{sl}(V_X(T,n))$ of $B_n$ are semisimple.
\item Suppose that $X$ is self-dual, that every simple object of $\cD$ occurs in $X^{\otimes3}$, and that $N_{S,X}^T\le1$ for all simple objects $S$ and $T$. Let $\mathcal S$ be a set of simple objects of $\cD$ such that:
\begin{enumerate}
\item[(1')] If $S\in\mathcal S$, then $\dim V_X(S,3)\ge3$, the image of $B_3$ in $\PGL(V_X(S,3))$ is infinite, and $\mathfrak{sl}(V_X(S,3))$ is irreducible and does not occur in $\End(V_X(T,3))$ for $T\not\cong S$.
\item[(2')] For every simple object $T$ there is $S\in\mathcal S$ such that $T$ occurs in $S\otimes X$ and $\pi_S\sigma_3$ is nonzero on $V_X(S,3)$.
\item[(3')] The representations $V_X(T,4)$ of $B_4$, for $T$ simple, are irreducible and pairwise non-isomorphic for non-isomorphic $T$.
\end{enumerate}
Then $F(X)$ and $F(\mathcal S)$ satisfy the assumptions of \Autoref{thm:induction}.
\end{enumerate}
\end{lemma}

\begin{proof}
The monoidal structure of $F$ \parencite[Definitions~2.4.1 and~8.1.7]{EGNO2015} gives isomorphisms $J_n\colon F(X)^{\otimes n}\to F(X^{\otimes n})$ with $F(u_i)J_n=J_nu_i$, and $f\mapsto J_n^{-1}F(f)$ is the isomorphism in (1). In $\cC$, the representations are unitary, also on the endomorphism spaces with the form $(Y,Z)\mapsto\tr(Y^\dagger Z)$, hence semisimple. For (2), the properties in (1')--(3') carry over along these isomorphisms. Condition~(\ref{cond:three}) then follows from \Autoref{lem:start}, and condition~(\ref{cond:overlap}) since the decomposition \eqref{eq:branching} is orthogonal in $\cC$.
\end{proof}

\section{Application to the Haagerup center}\label{sec:computations}

Let $\cH_3$ be the Haagerup fusion category denoted by $H_3$ in \textcite{GS2012}. It is unitary, see the introduction, so its unitary center $\cC=\cZ^*(\cH_3)$ is a unitary braided fusion category, see \Autoref{sec:transport}. By \Autoref{lem:transport}, we may verify the assumptions of \Autoref{thm:induction} for $\cC$ in the Drinfeld center $\cZ(\cH_3)$, of which we have an explicit model, described below. We do this for one object $X\in\mus$ by explicit computations, and then we show that the other five objects in $\mus$ are Galois conjugate to $X$.

We use the model of $\cH_3$ from \textcite{MTV2026}. It is obtained by a gauge transformation from the $F$-symbols of $\cH_3$ computed by \textcite{OSW2019}, and it is defined, with its pivotal structure, over a number field $L$ of degree four \parencite[Theorem~4.10(1) and the end of Section~4]{MTV2026}. With respect to a suitable embedding $L\hookrightarrow\CC$, it becomes equivalent to $\cH_3$ after extension of scalars to $\CC$ \parencite[Sections~2.2 and~3]{MTV2026}. In TensorCategories.jl \parencite{TensorCategories2026}, we load it by its code in the AnyonWiki \parencite[Section~2.1]{AnyonWiki2026}:
\begin{lstlisting}[style=paper]
julia> using TensorCategories, Oscar
julia> H = anyonwiki(6,1,2,8,1,0,1)
Fusion Category 6_1_2_8_1_0_1
julia> degree(base_ring(H))
4
\end{lstlisting}

Using the algorithm of M\"aurer and me \parencite{MT2026}, M\"aurer, Vercleyen, and I computed the Drinfeld center of the model of $\cH_3$ above over a splitting field \parencite[Section~1]{MTV2026}. This gives a model of $\cZ(\cH_3)$ over the number field $K=L(\zeta_{39})$ of degree $48$, where $\zeta_m=e^{2\pi i/m}$ \parencite[Section~3.2]{MTV2026}. It is given by its $F$-symbols and $R$-symbols: for each triple of simple objects the associator, and for each pair of simple objects the braiding, is given by matrices with respect to fixed bases of the spaces $\Hom(T,P\otimes Q)$ with $P,Q,T$ simple. These bases are not orthonormal \parencite[Remark~3.1]{MTV2026}, so the matrices of the braid group representations that we compute from them need not be unitary. After extension of scalars from $K$ to $\CC$, the model becomes braided equivalent to $\cZ(\cH_3)$, so \Autoref{lem:transport} applies to it.

We load the model of $\cZ(\cH_3)$ in TensorCategories.jl as follows. Loading takes about half an hour, and all further
computations in this section take a few minutes. We give the complete code together with its output:

\noindent\begin{minipage}{\linewidth}
\begin{lstlisting}[style=paper]
julia> C = haagerup_H3_center();
julia> K = base_ring(C);
julia> degree(K)
48
\end{lstlisting}
\end{minipage}

We denote the twelve simple objects of $\cZ(\cH_3)$ by
$T_1,\ldots,T_{12}$ as in \textcite[Section~3.3]{MTV2026}. All of them are self-dual. Their dimensions and twists are given in
\Autoref{tab:simples}, see also \textcite{Izumi2001} and
\textcite[Section~2.3]{EvansGannon2011}. We have
\[
 \mus=\{T_7,T_8,T_9,T_{10},T_{11},T_{12}\} .
\]
In the notation of \textcite{HRW2008}, $T_9=\mu_1$ and $T_7=\mu_2$. The
two representations discussed there are $V_{T_9}(T_7,3)$ and
$V_{T_9}(T_9,3)$.

\begin{table}[!h]
\centering
\begin{tabular}{ccc@{\qquad\qquad}ccc}
\toprule
Object & Dimension & Twist & Object & Dimension & Twist\\
\midrule
$T_1=\mathbf1$ & $1$ & $1$ & $T_7$ & $3d$ & $\gamma^{-2}$\\
$T_2$ & $1+3d$ & $1$ & $T_8$ & $3d$ & $\gamma^{-6}$\\
$T_3$ & $2+3d$ & $1$ & $T_9$ & $3d$ & $\gamma^{2}$\\
$T_4$ & $2+3d$ & $1$ & $T_{10}$ & $3d$ & $\gamma^{-5}$\\
$T_5$ & $2+3d$ & $\omega^{-1}$ & $T_{11}$ & $3d$ & $\gamma^{6}$\\
$T_6$ & $2+3d$ & $\omega$ & $T_{12}$ & $3d$ & $\gamma^{5}$\\
\bottomrule
\end{tabular}
\caption{The simple objects of $\cZ(\cH_3)$. Here, $d=(3+\sqrt{13})/2$,
$\gamma=e^{2\pi i/13}$, and $\omega=e^{2\pi i/3}$.}
\label{tab:simples}
\end{table}

\FloatBarrier
\subsection{Matrices of the braid group representations}\label{sec:matrices}

We now fix $X=T_9$. The following code first defines the list \texttt{T} of the simple objects in the order $T_1,\ldots,T_{12}$ and sets \texttt{X} to $T_9$. Then it computes the matrix $N_X$ with entries $(N_X)_{ij}=N_{T_i,X}^{T_j}$:

\smallskip\noindent\begin{minipage}{\linewidth}
\begin{lstlisting}[style=paper]
julia> T = simples(C); X = T[9];
julia> N = multiplication_table(C)[:,9,:]
12×12 Matrix{Int64}:
 0  0  0  0  0  0  0  0  1  0  0  0
 0  1  1  1  1  1  1  1  0  1  1  1
 0  1  1  1  1  1  1  1  1  1  1  1
 0  1  1  1  1  1  1  1  1  1  1  1
 0  1  1  1  1  1  1  1  1  1  1  1
 0  1  1  1  1  1  1  1  1  1  1  1
 0  1  1  1  1  1  1  0  1  1  0  1
 0  1  1  1  1  1  0  0  1  1  1  1
 1  0  1  1  1  1  1  1  1  0  1  1
 0  1  1  1  1  1  1  1  0  1  1  0
 0  1  1  1  1  1  0  1  1  1  1  0
 0  1  1  1  1  1  1  1  1  0  0  1
\end{lstlisting}
\end{minipage}\smallskip

\noindent
All entries are $0$ or $1$. So, every simple object occurs at most once in $S\otimes X$ for every simple object $S$, as \Autoref{thm:induction} requires.

We implemented the representations $V_X(T,n)$ in general in TensorCategories.jl. For objects $X$ and $T$ of a braided category, it forms $X^{\otimes n}$, bracketed from the left, and the automorphisms $u_i$ with the associators inserted, and it gives the matrix of $f\mapsto u_i\circ f$ with respect to a basis of $V_X(T,n)$. In our model, objects are given as direct sums of the simple objects $T_1,\ldots,T_{12}$, and this basis consists of the morphisms $(f\otimes\id_X)\circ g$, where $S$ runs over the simple objects with $N_{S,X}^T=1$ in the order $T_1,\ldots,T_{12}$, $f$ runs over the basis of $V_X(S,n-1)$ constructed in the same way, and $g$ is the fixed basis vector of $\Hom(T,S\otimes X)$. This is the basis given by fusion trees. It consists of the bases of the summands $V_X(S,n-1)$ in \eqref{eq:branching}, one after the other.

To describe how the braid group acts in this basis, we first consider the case $n=3$. The generator
$\sigma_1$ acts by $c_{X,X}\otimes\id_X$ on $(X\otimes X)\otimes X$. A basis vector of $V_X(T,3)$ is of the form $(f\otimes\id_X)\circ g$ with $f\in V_X(S,2)=\Hom(S,X\otimes X)$. This space is one-dimensional, since all entries of $N_X$ are at most $1$, so $c_{X,X}\circ f=R_{X,X}^Sf$ for a scalar $R_{X,X}^S$, the $R$-symbol. Hence, the matrix of
$\sigma_1$ is diagonal. The generator $\sigma_2$ braids the last two factors, so we have
to change the parentheses first. It acts by
\[
 a^{-1}\circ(\id_X\otimes c_{X,X})\circ a ,
\]
where $a\colon(X\otimes X)\otimes X\to X\otimes(X\otimes X)$ is the
associator. Since $\id_X\otimes c_{X,X}$ is diagonal in the basis of
$\Hom(T,X\otimes(X\otimes X))$ constructed in the analogous way, the matrix of
$\sigma_2$ is a diagonal matrix which is conjugated by a matrix of $F$-symbols. So, the eigenspaces of $\sigma_1$ are spanned by basis vectors, and those of $\sigma_2$ are obtained from such subspaces by the inverse of the matrix of $F$-symbols. For larger $n$, the first
$n-2$ generators act on each summand $V_X(S,n-1)$ by their matrices on $V_X(S,n-1)$, and the last one is
obtained as in the case $n=3$, with the first factor $X$ replaced by $X^{\otimes(n-2)}$.

The following computes the representations $V_X(T,3)$ for all $T$:
\begin{lstlisting}[style=paper]
julia> ρ3 = braid_group_representation(X, T, 3);
julia> println(dim.(ρ3))
[1, 8, 9, 9, 9, 9, 7, 7, 10, 7, 7, 8]
julia> A, B = matrices(ρ3[9]);
julia> is_diagonal(A), is_diagonal(B), A*B*A == B*A*B
(true, false, true)
\end{lstlisting}
The second line prints the dimensions of the twelve spaces. The function \texttt{matrices} returns the matrices of the generators. TensorCategories.jl uses row vectors, i.e., its matrices are the transposes of those acting on column
vectors. This does not matter for anything we compute below. For $T_9$, we see that the matrix of $\sigma_1$ is diagonal, that the matrix of $\sigma_2$ is not, and that they satisfy the braid relation. To give an idea of the complexity, the entries of the latter matrix have about $100{,}000$ characters when printed in full, and those of the $90\times90$ matrix of $\sigma_3$ on $V_X(T_3,4)$, which we use in \Autoref{sec:verification}, have more than $1.1$ million. From the dimensions we see that every simple object occurs in
$X^{\otimes3}$, and then also in $X^{\otimes n}$ for all $n\ge3$, as shown in the proof of \Autoref{lem:span}. Hence, the assumptions of \Autoref{lem:transport}(2) on the fusion rules hold. It remains to find a set
$\mathcal S$ satisfying (1')--(3').

\subsection{Reduction modulo a prime}\label{sec:reduction}

Many arguments below come down to showing that a system of linear equations with
coefficients in $K$ has only the obvious solutions. Solving large systems over $K$ is expensive, so we reduce
modulo a prime. Let $p=1000039$ and write $K=\QQ(a)$, where $a$ is the generator of $K$ chosen in TensorCategories.jl. Its
minimal polynomial $f$ is monic of degree $48$ with integer coefficients, and the reduction of $f$ modulo $p$
has the root $12152$. Hence, there is a ring morphism
\[
 \mathrm{red}\colon\ZZ_{(p)}[a]\longrightarrow\FF_p,\qquad a\longmapsto12152,
\]
where $\ZZ_{(p)}$ is the localization of $\ZZ$ at $p$.
We reduce the matrices of the generators:
\begin{lstlisting}[style=paper]
julia> F = GF(1000039); r = F(12152);
julia> f = defining_polynomial(K);
julia> iszero(evaluate(f, r))
true
julia> red = hom(K, F, r);
julia> reduce_matrices(ρ) = [map_entries(red, M) for M in matrices(ρ)];
julia> G3 = reduce_matrices.(ρ3);
\end{lstlisting}
This would fail if one of the entries were not contained in $\ZZ_{(p)}[a]$,
because then we would divide by zero in $\FF_p$. For a matrix $M$ with entries in $\ZZ_{(p)}[a]$, a
nonzero minor of $\mathrm{red}(M)$ is the reduction of a nonzero minor of
$M$. Hence,
\begin{equation}\label{eq:rank}
 \operatorname{rank}\mathrm{red}(M)\le\operatorname{rank}M .
\end{equation}
So, the dimension of the solution space over $K$, and thus over $\CC$, is at most the
dimension of the solution space of the reduced system. In particular, if we find no nonzero solution over $\FF_p$, there is none over $\CC$.

\subsection{The conditions of the theorem}\label{sec:verification}

\begin{proposition}\label{prop:conditions}
The conditions (1'), (2'), and (3') of \Autoref{lem:transport} hold for $\mathcal S=\{T_7,T_9\}$.
\end{proposition}

\subsubsection*{Condition (1')}
Let $j\in\{7,9\}$ and $m=\dim V_X(T_j,3)$. We have $m\ge3$, so for condition (1') it remains to show that the image of $B_3$ in $\PGL(V_X(T_j,3))$ is infinite, and that $\mathfrak{sl}(V_X(T_j,3))$ is irreducible and does not occur in $\End(V_X(T_i,3))$ for $i\ne j$. First, we show that the image is infinite. Let $\beta\in B_3$ be a braid with exponent
sum zero. Since $\sigma_1$ and $\sigma_2$ have the same determinant, $\beta$ is of determinant one on $V_X(T_j,3)$. Suppose that the image of $B_3$ in $\PGL(V_X(T_j,3))$ is finite.
Then a power of $\beta$ acts by a scalar. This scalar is of determinant one, so it is a root of unity. Hence, $\beta$ acts by an operator of finite
order, its trace is a sum of $m$ roots of unity, and the same holds for all Galois conjugates of the trace. In particular, all these conjugates are of
absolute value at most $m$. We
take $\beta=\sigma_1\sigma_2^{-1}$ for $j=9$ and $\beta=(\sigma_1\sigma_2^{-1})^2$ for $j=7$. For $j=7$, one computes that all conjugates of the trace of $\sigma_1\sigma_2^{-1}$ are of absolute value at most $7$, so this braid does not suffice. We compute the minimal polynomials over $\QQ$ of the traces:
\begin{lstlisting}[style=paper]
julia> W(j) = ρ3[j]([1,-2]);
julia> p9 = minpoly(tr(W(9)))
x^6 - 32*x^5 + 314*x^4 - 1125*x^3 + 1016*x^2 + 358*x - 181
julia> p9(QQ(17)) * p9(QQ(18)) < 0
true
julia> p7 = minpoly(tr(W(7)^2))
x^6 + 12*x^5 + 8*x^4 - 165*x^3 - 436*x^2 - 354*x - 79
julia> p7(QQ(-10)) * p7(QQ(-9)) < 0
true
\end{lstlisting}
Here, \texttt{[1,-2]} is the braid $\sigma_1\sigma_2^{-1}$. The first polynomial has a root between $17$ and $18$, and the second has a root between
$-10$ and $-9$. Since $m=10$ and $m=7$, respectively, the images are infinite.

Next, we consider the representation $\mathfrak{sl}(V_X(T_j,3))$ of $B_3$. It is of dimension $48$ for $j=7$ and $99$ for $j=9$. By \Autoref{lem:transport}(1), it is semisimple. If it is the direct sum of $r$ irreducible subrepresentations, the projections onto them are $r$ linearly independent elements of $\Hom_{B_3}\bigl(\mathfrak{sl}(V_X(T_j,3)),\End(V_X(T_j,3))\bigr)$. Hence, it is enough to show that
\[
 \dim\Hom_{B_3}\bigl(\mathfrak{sl}(V_X(T_j,3)),\End(V_X(T_i,3))\bigr)=\begin{cases}1&\text{if }i=j,\\0&\text{if }i\ne j.\end{cases}
\]
This space is the solution space of linear equations: if the generators of $B_3$ act by the matrices $M_1,M_2$ on the first and by $M_1',M_2'$ on the second representation, it corresponds to the space of matrices $H$ with $M_kH=HM_k'$ for $k=1,2$. The function \texttt{intertwiner\_basis} returns a basis of this space. The function \texttt{adjoint\_matrices} returns the matrices of the generators on $\mathfrak{sl}(V_X(T_j,3))$ with the option \texttt{space=:sl} and on $\End(V_X(T_i,3))$ with \texttt{space=:End}. We reduce them as above and compute the dimension for all $i$:
\begin{lstlisting}[style=paper]
julia> Ad(j; space) =
           [map_entries(red, M) for M in adjoint_matrices(ρ3[j]; space)];
julia> multiplicity(j, i) =
           length(intertwiner_basis(Ad(j; space=:sl), Ad(i; space=:End)));
julia> println([multiplicity(7, i) for i in 1:12])
[0, 0, 0, 0, 0, 0, 1, 0, 0, 0, 0, 0]
julia> println([multiplicity(9, i) for i in 1:12])
[0, 0, 0, 0, 0, 0, 0, 0, 1, 0, 0, 0]
\end{lstlisting}
By \eqref{eq:rank}, the dimension over $\CC$ is at most the one printed here. For $i=j$ it is at least one because of the inclusion. This proves condition (1').

\subsubsection*{Condition (2')}
Let $T$ be a simple object and $S\in\mathcal S$ such that $T$ occurs in $S\otimes X$. In a basis of $V_X(T,4)$ adapted to \eqref{eq:branching}, the matrix of $\pi_S\sigma_3$ on $V_X(S,3)$ is the diagonal block of the matrix of $\sigma_3$ belonging to the summand $V_X(S,3)$. The function \texttt{branching} implements the decomposition \eqref{eq:branching-general}. Given the representations $V_X(S,3)$ for all simple $S$, it returns $V_X(T,4)$ in the basis of the morphisms $(f\otimes\id_X)\circ g$, where $f$ and $g$ run over bases of $V_X(S,3)$ and $\Hom(T,S\otimes X)$. Since $\Hom(T,S\otimes X)$ is of dimension at most one, this basis is adapted to \eqref{eq:branching}. The function also returns a list \texttt{blocks}, which gives for each summand $V_X(S,3)$ the index of $S$ as \texttt{source} and its rows and columns as \texttt{range}. We compute the ranks of the reductions modulo $p$ of these blocks for all $T$ and $S$:
\begin{lstlisting}[style=paper]
julia> ρ4 = braid_group_representation(X, T, 4);
julia> β = [branching(ρ, ρ3) for ρ in ρ4];
julia> G4 = [reduce_matrices(b.representation) for b in β];
julia> # for each summand V_X(T_i,3) of V_X(T_j,4) with i in {7, 9}:
julia> # i and the rank of the diagonal block of σ₃ for this summand
julia> ranks(j) = [(B.source, rank(G4[j][3][B.range, B.range]))
                   for B in β[j].blocks if B.source in (7, 9)];
julia> for j in 1:12; println(j, ": ", ranks(j)); end
1: [(9, 10)]
2: [(7, 7)]
3: [(7, 7), (9, 10)]
4: [(7, 7), (9, 10)]
5: [(7, 7), (9, 10)]
6: [(7, 7), (9, 10)]
7: [(7, 7), (9, 10)]
8: [(9, 10)]
9: [(7, 7), (9, 10)]
10: [(7, 7)]
11: [(9, 10)]
12: [(7, 7), (9, 10)]
\end{lstlisting}
No list is empty, so every $T$ occurs in $S\otimes X$ for some $S\in\mathcal S$. All ranks are nonzero, hence so are the blocks themselves. This proves condition (2').

\subsubsection*{Condition (3')}
By \Autoref{lem:transport}(1), the representations $V_X(T,4)$ are semisimple, so they are irreducible if and only if their endomorphism algebras $\End_{B_4}(V_X(T,4))$ are of dimension one. Such an endomorphism algebra corresponds to the space of matrices commuting with the matrices of $\sigma_1,\sigma_2,\sigma_3$. The function \texttt{commutant\_basis} returns a basis of the matrices commuting with given matrices. We compute the dimensions after reduction modulo $p$:
\begin{lstlisting}[style=paper]
julia> println(dim.(ρ4))
[10, 80, 90, 90, 90, 90, 76, 76, 76, 72, 75, 76]
julia> println([length(commutant_basis(G)) for G in G4])
[1, 1, 1, 1, 1, 1, 1, 1, 1, 1, 1, 1]
julia> length(intertwiner_basis(G4[3], G4[4]))
0
\end{lstlisting}
The second list gives the dimensions of the reduced endomorphism algebras. By \eqref{eq:rank}, the endomorphism algebras over $\CC$ are of
dimension at most one. Since they contain the identity, all $V_X(T,4)$ are irreducible. To show that they are pairwise non-isomorphic, we use the full
twist
\[
 (\sigma_1\cdots\sigma_{n-1})^n\in B_n .
\]
By \eqref{eq:balancing}, it acts on $V_X(T,n)$ by the scalar $\theta_T\theta_X^{-n}$. Therefore, if $\theta_S\ne\theta_T$, the
representations $V_X(S,n)$ and $V_X(T,n)$ are not isomorphic. By
\Autoref{tab:simples}, the only simple objects with equal twists are
$T_1,T_2,T_3,T_4$. For these, the dimensions are $10,80,90,90$. So, we only have to distinguish $V_X(T_3,4)$ and
$V_X(T_4,4)$. The last line shows that there is no nonzero intertwiner between their reductions, so by \eqref{eq:rank} there is none
over $\CC$. This proves condition (3') and completes the proof of \Autoref{prop:conditions}.

\begin{corollary}\label{cor:T9}
\Autoref{thm:main} holds for $X=T_9$.
\end{corollary}

\begin{proof}
By \Autoref{prop:conditions} and \Autoref{lem:transport}, the assumptions of \Autoref{thm:induction} hold, so
\[
 G_{X,n}^\circ=\prod_T\SU(V_X(T,n))\quad\text{for all }n\ge4 .
\]
The spaces $V_X(T,n)$ are nonzero, as we have
seen in \Autoref{sec:matrices}. The density statements follow since $\SU(V)$ maps onto $\PU(V)$.
\end{proof}

\begin{remark}\label{rem:HRW}
By condition~(\ref{cond:three}), $G_{X,3}$ contains $\SU(V_X(T_7,3))$ and $\SU(V_X(T_9,3))$, each acting trivially on all the other spaces. In particular, the projective images of $B_3$ on the two representations discussed by \textcite[Section~6]{HRW2008} are dense.
\end{remark}

\subsection{The other objects}\label{sec:galois}

We show that the
objects in $\mus$ are Galois conjugate (for Galois conjugation of modular categories in general, see
\textcite{DavidovichHaggeWang2013}), and that everything we have computed is invariant under Galois conjugation.

Recall from the beginning of \Autoref{sec:computations} that our model of the Drinfeld center of $\cH_3$ is defined over $K=L(\zeta_{39})$. The extension $K/L$ is Galois. Let $\tau\in\Gal(K/L)$. Since
the $F$-symbols and the pivotal structure of our model of $\cH_3$ are defined over $L$, applying $\tau$ to the coefficients
of half-braidings and of morphisms maps objects of the center to objects of the
center, and this is compatible with the tensor product, the braiding, and the
pivotal structure. So, $\tau$ permutes the simple objects of $\cZ(\cH_3)$ and preserves
the fusion rules. If $T$ has twist $\theta_T$, then the twist of $\tau(T)$ is
$\tau(\theta_T)$.

\begin{lemma}
The group $\Gal(K/L)$ permutes the six objects in $\mus$ transitively.
\end{lemma}

\begin{proof}
The twists of the objects in $\mus$ are $\gamma^k$ with
$\gamma=\zeta_{13}$ and $k\in\{2,5,6,7,8,11\}$, see \Autoref{tab:simples}. These twists
are distinct, and all other simple objects have twists of order $1$ or $3$. So, we have to
show that $\Gal(K/L)$ permutes these six values transitively. The numbers $k$ are the
quadratic nonresidues modulo $13$. Hence, they are permuted transitively by
multiplication with quadratic residues, i.e., the six values form one orbit under
$\Gal(\QQ(\zeta_{13})/\QQ(\sqrt{13}))$. It remains to show that every element of this
group is induced by an element of $\Gal(K/L)$. For this it suffices to show that
$L\cap\QQ(\zeta_{39})=\QQ(\sqrt{13})$. Since the dimension $d$ lies in $L$,
we have $\sqrt{13}\in L$. Let $M=\QQ(\zeta_{39})$. This is a Galois extension of $\QQ$
of degree $24$ and $K=LM$. Therefore, $[M:L\cap M]=[K:L]=12$, and it follows that
$[L\cap M:\QQ]=2$.
\end{proof}

Now, let $X\in\mus$ and choose $\tau\in\Gal(K/L)$ with $X=\tau(T_9)$. With respect to
the bases obtained by applying $\tau$, the matrices of $B_n$ on
$V_X(\tau(T),n)$ are obtained by applying $\tau$ to the entries of the matrices on
$V_{T_9}(T,n)$. We claim that the assumptions of \Autoref{lem:transport}(2) hold for $X$ and
$\tau(\mathcal S)$. Indeed, in the proof for $T_9$ we have only used the
following information: the fusion rules; the dimensions of spaces of intertwiners and
endomorphism algebras, which are given by ranks of matrices over $K$; the fact that certain braids
act by operators of infinite order up to scalars; the fact that certain submatrices are nonzero; and the fact that the
twists of certain simple objects are distinct. All of this is invariant under applying $\tau$. As in the proof of \Autoref{cor:T9}, this proves \Autoref{thm:main} for $X$.

\printbibliography
\end{document}